\documentclass[12pt,a4paper]{article}
\usepackage{amsmath,amsthm,amsfonts,amssymb,mathtools}
\usepackage{geometry}
\usepackage{hyperref}
\usepackage{mathrsfs}
\usepackage{enumerate}
\usepackage{graphicx}
\usepackage[utf8]{inputenc}
\usepackage[T1]{fontenc}
\usepackage{booktabs}
\usepackage{array}
\usepackage{color}
\usepackage{multirow}
\usepackage{float}
\usepackage{caption}
\usepackage{subcaption}
\usepackage{setspace}
\usepackage{cite}
\usepackage{url}
\usepackage{lipsum}
\usepackage{tikz}
\usetikzlibrary{arrows,shapes,positioning}

\theoremstyle{plain}
\newtheorem{theorem}{Theorem}[section]
\newtheorem{lemma}[theorem]{Lemma}
\newtheorem{proposition}[theorem]{Proposition}
\newtheorem{corollary}[theorem]{Corollary}

\newtheorem{remark}[theorem]{Remark}
\newtheorem{example}[theorem]{Example}

\newtheorem*{theoremA}{Theorem A}
\newtheorem*{theoremB}{Theorem B}
\newtheorem*{theoremC}{Theorem C}
\numberwithin{equation}{section}

\allowdisplaybreaks[2]
\newcommand{\R}{\mathbb R}
\newcommand{\C}{\mathbb C}
\newcommand{\Z}{\mathbb Z}
\newcommand{\Isom}{\operatorname{Isom}}
\newcommand{\Spec}{\operatorname{Spec}}
\newcommand{\Id}{\operatorname{Id}}

\newcommand{\OO}{\operatorname{O}}
\newcommand{\UU}{\operatorname{U}}

\newcommand{\diag}{\operatorname{diag}}
\newcommand{\secH}{\operatorname{sec}}
\newcommand{\inn}[2]{\langle #1,#2\rangle}
\newcommand{\norm}[1]{\lVert #1\rVert}

\newcommand{\ii}{\mathrm{i}}

\title{Clifford-Wolf Subgroups and the Homogeneity Conjecture for Randers Space Forms}
\author{Shaoxiang Zhang\thanks{Partially supported by Natural Science Foundation of Shandong Province (No. ZR2026MS0024), Science and Technology Support Plan for Youth Innovation of Colleges and Universities of Shandong Province of China (No. 2023KJ090).} \\ College of Mathematics and Systems Science, \\Shandong University of Science and Technology, \\Qingdao 266590, P.R. China \\ \texttt{zhangsx@sdust.edu.cn} \\[2ex]
Zaili Yan\thanks{Partially supported by the Zhejiang Provincial Natural Science Foundation of China under Grant No. LMS25A010010. Corresponding author.} \\ School of Mathematics and Statistics, \\Ningbo University, \\Ningbo 315211, P.R. China, \\ \texttt{yanzaili@nbu.edu.cn}}
\date{}

\begin{document}

\maketitle

\begin{abstract}
In this paper, we establish the homogeneity conjecture for homogeneous Randers manifolds of constant flag curvature and show that
the homogeneity assumption on the universal cover can be removed in the forward-complete setting whenever the group of covering transformations is nontrivial.
Our approach is based on Zermelo navigation and a global characterization of Clifford--Wolf translations in terms of the underlying Riemannian geometry.
In positive curvature, we classify mutually inverse Clifford--Wolf translations without assuming homogeneity, showing that their existence imposes at most two distinct
navigation speeds. When two distinct speeds occur, we derive explicit formulas for the displacement oscillations of the corresponding squares, leading to a rigidity theorem: the existence of a nontrivial Clifford--Wolf subgroup forces the Randers manifold to be homogeneous. In the non-Riemannian case, every such subgroup consists of scalar unitary transformations, and the corresponding discrete quotients are classified as homogeneous Randers lens spaces. Finally, we construct compact non-Riemannian counterexamples
to the homogeneity conjecture outside the constant flag curvature setting.


\end{abstract}

\section{Introduction}

This paper is concerned with the Homogeneity Conjecture for Randers spaces. In differential geometry, the interplay between local geometric structure and global symmetry has always been a central theme.

Recall that an isometry of a Riemannian manifold is called a Clifford--Wolf translation (or CW translation) if it moves every point the same distance. In his study of Riemannian space forms, Wolf observed that the covering transformations of a simply connected Riemannian cover of a homogeneous manifold are CW translations, and asked whether the converse holds when the cover is homogeneous \cite{Wolf1960,WolfVincent,Wolf2025}. This is known as the Homogeneity Conjecture. It has been verified for Riemannian space forms, symmetric spaces, homogeneous manifolds of nonpositive sectional curvature and several other classes of homogeneous spaces; see \cite{Wolf1964,Wolf2025} and the references therein. However, it is false in general \cite{XuDengCounter,YanZhang}.

In Finsler geometry, Deng and Wolf established the conjecture for symmetric spaces \cite{DengWolf}. CW translations and CW homogeneity of Randers spaces have been studied by Deng and Xu \cite{DengXuGeneral,DengXu,XuDengCW}. Wolf asked whether the homogeneity conjecture extends to Randers metrics  \cite[Section~15D]{Wolf2025}.

Let $(M,F)$ be a connected, simply connected Finsler manifold with
forward distance $d_F$. An isometry $a$ is a CW translation if
$d_F(x,a(x))$ is independent of $x\in M$, and we denote its constant
forward displacement by $\delta_F(a)$. A subgroup of $\Isom(M,F)$ is
called a CW subgroup if all its elements are CW translations. For a
homogeneous $(M,F)$ and a group $\Gamma$ acting freely and properly
discontinuously by isometries, the Finsler version of the homogeneity
conjecture asserts that
\begin{equation}\label{eq:conjecture}
 \Gamma\backslash(M,F)\text{ is homogeneous}
 \quad \text{if and only if} \quad \Gamma\text{ is a CW subgroup}.
\end{equation}
The necessity follows from the covering-space argument
(Corollary~\ref{cor:necessary}). Unlike in Riemannian geometry, a CW
translation of a nonreversible Finsler metric need not have a CW inverse.
This makes the study of CW subgroups distinct from that of individual
CW translations.

Motivated by Wolf's results for Riemannian space forms, we consider
Randers manifolds of constant flag curvature. Using the navigation
classification of Bao, Robles and Shen \cite{BRS}, we establish the
following result.

\begin{theoremA}
Let $(M,F)$ be a connected, simply connected homogeneous strongly convex Randers manifold of constant flag curvature
$K$ with $\dim M\geq 2$, $\Gamma \subset \Isom(M,F)$ act freely and properly discontinuously. Then \eqref{eq:conjecture} holds.
\end{theoremA}

For positive flag curvature, we obtain a classification of CW subgroups
and their quotients in the non-Riemannian case.

\begin{theoremB}
Let $(M,F)$ be a connected, simply connected homogeneous
non-Riemannian strongly convex Randers manifold of positive
constant flag curvature with $\dim M\geq 2$. After normalizing the flag curvature
to one, $(M,F)$ is isometric to the sphere
$S^{2m-1}\subset\mathbb C^m$, $m\geq 2$, with navigation
data $(h,W)$, where $h$ is the standard round metric and
$W(x)=six$ for some $0<s<1$.
Then the following assertions hold:
\begin{enumerate}
    \item The full isometry group of $(M,F)$ is $U(m)$.

    \item An isometry $A\in U(m)$ and its inverse $A^{-1}$
    are both CW translations if and only if
    \[
        A\in Z(U(m))
        =\{e^{i\theta}I_m:\theta\in\mathbb R\}.
    \]

    \item Every CW subgroup $\Gamma$ is contained in
    $Z(U(m))$. If $\Gamma$ acts properly discontinuously, then
    \[
        \Gamma=\Gamma_k
        =\{e^{2\pi ij/k}I_m:0\leq j<k\}
    \]
    for some integer $k\geq 1$.

    \item The corresponding quotient is a homogeneous Randers
    lens space $L^{2m-1}(k;1,\ldots,1)$, with full isometry
    group $U(m)/\Gamma_k$ and fundamental group
    $\mathbb Z/k\mathbb Z$.
\end{enumerate}
\end{theoremB}

Moreover, previous studies of CW translations on Randers spheres have primarily focused on homogeneous metrics and Killing vector fields of constant length. In this paper, we also investigate CW translations on Randers spheres without an a priori homogeneity assumption. By establishing a normal form for pairs of mutually inverse CW translations and analyzing the displacement functions of their squares, we obtain the following rigidity result.

\begin{theoremC}
Let $(M,F)$ be a connected, simply connected, forward-complete
strongly convex Randers manifold of positive constant flag curvature with $\dim M\geq 2$.
If $\Isom(M,F)$ contains a nontrivial CW subgroup, then $(M,F)$ is homogeneous.
In particular, if this subgroup acts properly discontinuously, the
corresponding quotient is homogeneous.
\end{theoremC}

Theorem~C follows from the following stronger result.

\begin{theorem}\label{thm:threeintro}
Let $(M,F)$ satisfy the hypotheses of Theorem~C, and let
$A\ne\Id$ be an isometry such that $A$ and $A^{-1}$ are CW translations.
Write $c=\delta_F(A)$ and $d=\delta_F(A^{-1})$. If $c\geq d$, $A^2$ is CW; if $d>c$, $(A^{-1})^2$ is CW.
Then $(M,F)$ is homogeneous. If $F$ is non-Riemannian, $A$ is scalar
unitary in the model of Theorem~B.
\end{theorem}

However, even in dimension three,the two conditions on $A, A^{-1}$ alone do not imply homogeneity. The key to the proof is that a CW inverse pair allows at most two
navigation speeds. If both speeds occur, the square on the side of
larger displacement cannot be CW, whereas the other square is CW
precisely when the smaller displacement is at most $\pi/2$ in
curvature-one units. For forward-complete covers of nonpositive constant
flag curvature, a nontrivial CW subgroup forces the metric to be
Randers--Minkowski. We also construct compact counterexamples to
\eqref{eq:conjecture} among homogeneous non-Riemannian Randers manifolds
without constant flag curvature.

The paper is organized as follows. Section~\ref{sec:models} reviews the
homogeneous Randers space forms and establishes a global distance formula
for Killing navigation. Section~\ref{sec:homogeneity} characterizes CW
translations on homogeneous Randers spheres and proves Theorems~A and~B.
Section~\ref{sec:rigidity} proves Theorem~C and gives examples illustrating
the sharpness of the positive-curvature rigidity results.
Section~\ref{sec:extensions} treats forward-complete covers of nonpositive
curvature, completes the homogeneity equivalence for forward-complete
Randers covers of constant flag curvature with nontrivial deck groups,
and constructs counterexamples outside constant flag curvature.

\section{Preliminaries}\label{sec:models}

Throughout, Randers metrics are smooth and strongly convex. The dimension
is at least two. We use forward distance and do not assume reversibility.

\subsection{Navigation and homogeneous Randers spaces}
A Randers metric has the form $F=\alpha+\beta$, where $\alpha$ is a
Riemannian norm and $\beta$ is a one-form satisfying $\norm{\beta}_\alpha<1$.
Equivalently, it is determined by unique navigation data $(h,W)$ consisting
of a Riemannian metric $h$ and a vector field $W$ with $\norm{W}_h<1$.
Writing $\lambda=1-h(W,W)$, one has
\begin{equation}\label{eq:nav}
 F(x,y)=\frac{\sqrt{\lambda h(y,y)+h(W,y)^2}-h(W,y)}{\lambda}.
\end{equation}
For $y\ne0$, this is equivalent to
\[
 \norm{\frac{y}{F(x,y)}-W(x)}_h=1.
\]
In particular the closed tangent unit balls satisfy
\begin{equation}\label{eq:balls}
 B_F(x,1)=W(x)+B_h(x,1).
\end{equation}

\begin{lemma} \cite{BRS} \label{lem:isom}
If $F$ has navigation data $(h,W)$, then
\[
 \Isom(M,F)=\{a\in\Isom(M,h):a_*W=W\}.
\]
\end{lemma}

We shall use the following theorem of Bao, Robles and Shen \cite[Theorem~3.1]{BRS}.
A strongly convex Randers metric has constant flag curvature $K$ if and
only if its navigation data satisfy
\begin{equation}\label{eq:BRS}
 \secH_h=K+\frac{\sigma^2}{16},\qquad
 \mathcal L_W h=-\sigma h
\end{equation}
for a constant $\sigma\in\R$. In particular, if $h$ is non-flat, then
$\sigma=0$. Indeed, the local flow of a homothetic vector field rescales
$h$ by $e^{-\sigma t}$, so a non-zero constant sectional curvature forces
$\sigma=0$.

We next establish a criterion for the homogeneity of Randers quotient spaces in terms of the centralizer of the group of covering transformations. For the corresponding Riemannian results,  see \cite[Lemma~1.2 and Proposition~1.3]{Wolf2025}.

\begin{lemma}\label{lem:centralizer}
Let $(M,F)$ be a connected, simply connected Randers manifold and
$\Gamma$ be a subgroup of $I=\Isom(M,F)$ acting freely and properly
discontinuously. Equip $N=\Gamma\backslash M$ with the induced Randers
metric $\bar F$. Write $N_I(\Gamma)$ and $C_I(\Gamma)$ for the normalizer
and centralizer of $\Gamma$ in $I$, and $G^0$ for the identity component
of a Lie group $G$. Then
\begin{align}
 \Isom(N,\bar F)&\cong N_I(\Gamma)/\Gamma,\label{eq:normalizer}\\
 \Isom(N,\bar F)^0&\cong C_I(\Gamma)^0/
     (C_I(\Gamma)^0\cap\Gamma).\label{eq:centralizer}
\end{align}
Moreover, $N$ is homogeneous if and only if $C_I(\Gamma)^0$ acts
transitively on $M$.
\end{lemma}
\begin{proof}
Write $p:M\to N$ for the universal covering. Isometries of $N$ lift
to isometries normalizing $\Gamma$ and all such isometries descend.
The descent homomorphism has kernel $\Gamma$ and is continuous since
it is locally given by $a\mapsto p\circ a\circ s$ for a local section $s$.
By Lemma~\ref{lem:isom} the isometry groups are Lie groups, and proper
discontinuity makes $\Gamma$ closed and discrete, hence its normalizer
is closed. The open mapping theorem for second-countable locally compact
groups now gives the Lie group isomorphism \eqref{eq:normalizer}.

Because $\Gamma$ is discrete, conjugation by $N_I(\Gamma)^0$ fixes
every element of $\Gamma$. Hence $N_I(\Gamma)^0=C_I(\Gamma)^0$.
Taking identity components in \eqref{eq:normalizer} gives
\eqref{eq:centralizer}.

If $C_I(\Gamma)^0$ is transitive on $M$, its descended group is
transitive on $N$. Conversely, if $N$ is homogeneous, $\Isom(N,\bar F)^0$
acts transitively because $N$ is connected. By \eqref{eq:centralizer}
and the fact that $p$ is a local diffeomorphism, every $C_I(\Gamma)^0$-orbit
has full dimension in $M$ and is open. Connectedness of $M$ then gives
transitivity.
\end{proof}

\begin{corollary}\label{cor:necessary}
If $\Gamma\backslash(M,F)$ is homogeneous, then $\Gamma$ is a CW subgroup.
In addition, the universal cover $(M,F)$ is homogeneous.
\end{corollary}
\begin{proof}
For $a\in C_I(\Gamma)^0$ and $\gamma\in\Gamma$,
\[
 d_F(a(x),\gamma a(x))=d_F(a(x),a\gamma(x))=d_F(x,\gamma(x)).
\]
Apply transitivity in Lemma~\ref{lem:centralizer}.
\end{proof}

We next recall the classification of homogeneous Randers manifolds of constant flag curvature. The negative curvature
case follows from the results of Deng and Hou \cite{DengHou2009}, while the positive curvature case was treated by Deng \cite{Deng2010}.
For convenience, we give a unified description of these spaces in terms of navigation data.

\begin{proposition}\label{prop:models}
Let $(M,F)$ be a connected, simply connected homogeneous
Randers manifold of constant flag curvature $K$, with
navigation data $(h,W)$. Then $h$ is a complete Riemannian
metric of constant sectional curvature $K$, and $W$ is a
Killing vector field of constant length. More precisely,
\begin{enumerate}
    \item If $K<0$, then $W=0$, and $(M,F)$ is a
    Riemannian hyperbolic space.

    \item If $K=0$, then $h$ is Euclidean and $W$ is
    parallel. Thus $(M,F)$ is a Randers--Minkowski space.

    \item If $K>0$, then $(M,h)$ is a round sphere.
    Either $W=0$, or, after normalizing $K=1$,
    \[
        M=S^{2m-1}\subset\mathbb C^m,\qquad
        W(x)=six,
    \]
    where $m\geq 2$ and $0<s<1$.
\end{enumerate}
Conversely, all the above Randers spaces are homogeneous.
\end{proposition}

\begin{proof}
Since every isometry of $(M,F)$ preserves the navigation
data $(h,W)$, the homogeneity of $(M,F)$ implies that
$(M,h)$ is homogeneous and hence complete, and that
$h(W,W)=s^2$ for some constant $0\leq s<1$.

By the navigation classification of Bao, Robles and Shen,
there exists a constant $\sigma$ such that
\[
    \sec_h=K+\frac{\sigma^2}{16},
    \qquad
    \mathcal L_W h=-\sigma h.
\]
Since
\[
    0=W(h(W,W))
      =(\mathcal L_W h)(W,W)
      =-\sigma s^2,
\]
we have $\sigma=0$ whenever $s>0$. If $s=0$, then
$W=0$ and hence $\sigma=0$ as well.
Consequently, $h$ has constant sectional curvature $K$
and $W$ is a Killing vector field of constant length.

For any unit tangent vector $X$, the Jacobi equation,
together with the constancy of $h(W,W)$, gives
\begin{equation}
    \|\nabla_X W\|_h^2
    =K\bigl(s^2-h(W,X)^2\bigr).
\end{equation}

If $K<0$, taking $X$ perpendicular to $W$ whenever
$W\neq 0$, we obtain $W=0$.
If $K=0$, the above identity implies that $\nabla W=0$.
These give (1) and (2), respectively.

Now suppose that $K>0$. After normalizing $K=1$,
we may identify $(M,h)$ with a unit round sphere.
The Killing vector field $W$ is of the form $W(x)=Bx,\  B\in\mathfrak{so}(n+1)$,
where $n=\dim M$. Since $\|Bx\|^2=s^2$ for every
unit vector $x$, we obtain 
$$B^2=-s^2I$$.
If $s=0$, then $W=0$. Otherwise, $J=B/s$ is an
orthogonal complex structure on $\mathbb R^{n+1}$.
Hence $n+1=2m$, and, under a suitable identification
of $\mathbb R^{2m}$ with $\mathbb C^m$, we have $W(x)=six$. This proves (3).

Conversely, the hyperbolic isometry group, the Euclidean
translation group, the orthogonal group and the unitary
group $U(m)$, respectively, act transitively on the
corresponding models and preserve their navigation data.
Thus all these Randers spaces are homogeneous.
\end{proof}

\subsection{A global distance formula for Killing navigation}

We now establish a global distance formula for Killing navigation. The metric need
not have constant sectional curvature.  Let $(M,h)$ be
complete and connected, and suppose $W$ is a Killing field with
\begin{equation}\label{eq:uniform}
 s_0:=\sup_{x\in M}\norm{W(x)}_h<1.
\end{equation}
Its flow $\varphi_t$ is defined for all real $t$ and consists of $h$-isometries. Let $F$ be the Randers metric determined by the navigation data $(h,W)$.

\begin{lemma}\label{lem:reachable}
For any $x,y\in M$ and $t\geq0$,
\begin{equation}\label{eq:reachable}
 d_F(x,y)\leq t\quad\Longleftrightarrow\quad
 d_h(x,\varphi_{-t}(y))\leq t.
\end{equation}
\end{lemma}

\begin{proof}
Since
\[
    \frac{\|v\|_h}{1+s_0}
    \leq F(v)\leq
    \frac{\|v\|_h}{1-s_0},
\]
the completeness of $(M,h)$ implies both forward and
backward completeness of $(M,F)$.

The case $t=0$ is immediate. For $t>0$, let
$\gamma:[0,t]\to M$ be a piecewise smooth curve from
$x$ to $y$, and set
\[
    \eta(r)=\varphi_{-r}(\gamma(r)).
\]
Then $\eta$ joins $x$ to $\varphi_{-t}(y)$. Since
$\varphi_r$ consists of $h$-isometries, we have
\[
    \|\dot\eta(r)\|_h
    =\|\dot\gamma(r)-W(\gamma(r))\|_h.
\]
By the navigation construction,
\[
    F(\dot\gamma(r))\leq 1
    \quad\Longleftrightarrow\quad
    \|\dot\eta(r)\|_h\leq 1.
\]
Conversely, any such curve $\eta$ determines a curve
$\gamma$ by $\gamma(r)=\varphi_r(\eta(r))$.

By the completeness of the two metrics and the
existence of minimizing geodesics, we conclude that
\[
    d_F(x,y)\leq t
    \quad\Longleftrightarrow\quad
    d_h(x,\varphi_{-t}(y))\leq t.
\]
\end{proof}

As a consequence of the above lemma, we obtain the
following distance formula.

\begin{proposition}\label{thm:distance}
For any $x,y\in M$, the equation
\begin{equation}\label{eq:distance}
    d_h(x,\varphi_{-t}(y))=t,\qquad t\geq 0,
\end{equation}
has a unique solution $t=d_F(x,y)$.
\end{proposition}

\begin{proof}
Let $g(t)=d_h(x,\varphi_{-t}(y))-t$.
For $t_2>t_1\geq 0$, we have
\begin{equation}\label{eq:decreasing}
    g(t_2)-g(t_1)
    \leq -(1-s_0)(t_2-t_1).
\end{equation}
Thus $g$ is strictly decreasing. Since $g(0)\geq 0$
and $g(t)\to-\infty$ as $t\to\infty$, there exists
a unique $t_0\geq 0$ such that $g(t_0)=0$.
By Lemma~\ref{lem:reachable},
\[
    d_F(x,y)\leq t
    \quad\Longleftrightarrow\quad
    g(t)\leq 0
    \quad\Longleftrightarrow\quad
    t\geq t_0.
\]
Hence $t_0=d_F(x,y)$.
\end{proof}

Applying the above distance formula to isometries, we obtain the following characterization of CW translations in terms of navigation data.

\begin{corollary}\label{cor:navCW}
Suppose $a\in\Isom(M,F)$ and $c\geq0$. Then $a$ is an $F$-CW translation
of displacement $c$ if and only if $\varphi_{-c}\circ a$ is an $h$-CW
translation of displacement $c$.
\end{corollary}
\begin{proof}
By Lemma~\ref{lem:isom}, $a$ preserves $h$ and $W$, so it commutes with
$\varphi_t$. The composite $\varphi_{-c}\circ a$ is an $h$-isometry. The
claim now follows by applying Proposition~\ref{thm:distance} with $y=a(x)$
for every $x\in M$.
\end{proof}

\begin{remark}\label{rem:notHom}
The correction \(a\mapsto\varphi_{-\delta_F(a)}a\) depends on
the constant forward displacement \(\delta_F(a)\).
Applying it to a subgroup requires controlling how its individual
displacements behave under multiplication.
\end{remark}

\section{The homogeneity conjecture for Randers space forms}\label{sec:homogeneity}

\subsection{Spectral characterization and inverse rigidity}\label{sec:spectral}

In this subsection, let $S^{2m-1}\subset\C^m$, $m\geq2$, carry the round unit
metric $h$ and the wind $W(x)=s\ii x$, where $0<s<1$. Denote the navigation
metric by $F_s$. Its flow is $\varphi_t(x)=e^{\ii st}x$. The Hermitian
inner product is $x^*y$. 

Since the full isometry group of the round sphere is
$O(2m)$, by Lemma~\ref{lem:isom} we have
\[
    \operatorname{Isom}(S^{2m-1},F_s)
    =\{A\in O(2m):AJ=JA\}=U(m),
\]
where $J$ is the standard complex structure on
$\mathbb R^{2m}$.

\begin{lemma}\label{lem:roundspec}
Let $B\in\UU(m)$ and $c\in[0,\pi]$. Then the following are equivalent:
\begin{enumerate}
\item $d_h(x,Bx)=c$ for every unit vector $x$;
\item $B+B^*=2\cos c\,I_m$;
\item $\Spec(B)\subseteq\{e^{\ii c},e^{-\ii c}\}$.
\end{enumerate}
\end{lemma}

\begin{proof}
Since
\[
    \cos d_h(x,Bx)
    =\operatorname{Re}(x^*Bx)
    =\frac12x^*(B+B^*)x,
\]
Hermitian polarization gives the equivalence of
$(1)$ and $(2)$. Since $B$ is unitarily diagonalizable,
$(2)$ is equivalent to the condition that every
eigenvalue of $B$ has real part $\cos c$,
which is precisely $(3)$.
\end{proof}

Combining Corollary~\ref{cor:navCW} with
Lemma~\ref{lem:roundspec} , we obtain the following
spectral characterization of CW translations on
homogeneous Randers spheres.

\begin{proposition}\label{thm:spec}
An isometry $A\in U(m)$ is an $F_s$-CW translation
of displacement $c$ if and only if $c\in[0,\pi]$ and
\begin{equation}\label{eq:spec}
    \operatorname{Spec}(A)
    \subseteq\{e^{i(s+1)c},e^{i(s-1)c}\}.
\end{equation}
Equivalently,
\begin{equation}
    e^{-isc}A+e^{isc}A^*=2\cos c\,I_m.
\end{equation}
\end{proposition}

In particular, each such $A$ is unitarily conjugate to a matrix of the
form
\begin{equation}\label{eq:canonical}
 \diag\bigl(e^{\ii(s+1)c} I_p,e^{\ii(s-1)c}I_{m-p}\bigr),
 \qquad 0\leq p\leq m,
\end{equation}
with a zero-dimensional block omitted. Equivalently,
$A=e^{\ii sc}(\cos c\,I_m+\ii\sin c\,P)$ with $P=P^*$ and $P^2=I_m$.
For $0<c<\pi$ and $0<p<m$, these give noncentral CW translations.
At $c=0$ and $c=\pi$ the two listed eigenvalues coincide.

Although a CW translation of a Randers sphere need not be central in the isometry group, the situation is different when its inverse is also a CW translation.

\begin{theorem}\label{thm:inverse}
Let $0<s<1$. For $A\in\UU(m)$ the following conditions are equivalent:
\begin{enumerate}
\item $A$ and $A^{-1}$ are both $F_s$-CW translations;
\item $A$ is a scalar unitary matrix, that is, $A\in Z(\UU(m))$.
\end{enumerate}
\end{theorem}
\begin{proof}
If $A$ is scalar, both $A$ and its inverse commute with the transitive
isometry group $\UU(m)$, so their displacement functions are constant.

Conversely, suppose both are CW, with forward displacements $c$ and $d$,
respectively. The identity case is trivial. Assume for a contradiction
that $A$ is not scalar. By Proposition~\ref{thm:spec}, $0<c<\pi$ and both
of the distinct eigenvalues in \eqref{eq:spec} occur. Similarly
$0<d<\pi$. Put $B=e^{-\ii sc}A$ and $\omega=s(c+d)$. The eigenvalues of
$B$ are $e^{\pm\ii c}$, and those of
\[
 C=e^{-\ii sd}A^{-1}=e^{-\ii\omega}B^{-1}
\]
are $e^{\ii(c-\omega)}$ and $e^{-\ii(c+\omega)}$. Since $C$ is a round
CW translation of displacement $d$, Lemma~\ref{lem:roundspec} implies
\[
 \cos(c-\omega)=\cos d=\cos(c+\omega).
\]
Subtracting gives $2\sin c\sin\omega=0$. As $0<c<\pi$,
$\sin\omega=0$. But $0<\omega<2\pi$, so $\omega=\pi$. It follows that
$\cos d=-\cos c$, and since $c,d\in(0,\pi)$, we obtain $d=\pi-c$.
Therefore
\[
 \pi=\omega=s(c+d)=s\pi,
\]
contradicting $s<1$. Thus $A$ is scalar.
\end{proof}

\begin{corollary}\label{cor:subgroups}
A subgroup $\Gamma\leq\UU(m)$ is an $F_s$-CW subgroup if and only if
$\Gamma\subseteq Z(\UU(m))$. If it acts properly discontinuously, then
$\Gamma=\Gamma_k$ for some $k\geq1$.
\end{corollary}
\begin{proof}
For every $A\in\Gamma$ its inverse belongs to $\Gamma$; apply
Theorem~\ref{thm:inverse}. Conversely, scalar matrices commute with the
transitive isometry group and hence have constant displacement.
Proper discontinuity on the compact sphere forces $\Gamma$ to be finite.
Every finite subgroup of the circle group is the group of $k$th roots
of unity for some $k\geq1$.
\end{proof}

\subsection{Proof of the homogeneity conjecture and classification of quotients}\label{sec:proofA}

By Corollary~\ref{cor:necessary}, only the sufficiency of the CW subgroup
condition remains to be proved. Proposition~\ref{prop:models} reduces
this to the following cases.

We first recall the following immediate consequence of
Wolf's theorem \cite{Wolf1964}, since real
hyperbolic space has no Euclidean de Rham factor.

\begin{lemma}\label{lem:hyperbolic}
Every bounded-displacement isometry of real hyperbolic
space of dimension at least two is the identity.
\end{lemma}

When {\bf $K<0$}, Proposition~\ref{prop:models} shows that
$(M,F)$ is a real hyperbolic space. By
Lemma~\ref{lem:hyperbolic}, $\Gamma$ is trivial, and
hence the quotient is homogeneous.

For the flat case, we recall the following consequence
of the classification of Clifford translations on
Minkowski spaces by Deng and Wolf
\cite[Theorem~3.10]{DengWolf}.

\begin{proposition}\label{prop:flat}
The CW translations of a Randers--Minkowski space
are precisely its ordinary translations.
\end{proposition}

It follows that $\Gamma$ consists of translations, so the full
translation group commutes with $\Gamma$ and descends transitively to
the quotient. In particular the quotient is homogeneous. Such a discrete
translation subgroup is a lattice in its real span; if it has rank $r$,
the quotient is diffeomorphic to $\R^{n-r}\times T^r$.

For {\bf positive curvature}, we first consider {the round Riemannian case}.
The following classical result is due to Wolf \cite{WolfVincent}. We give a direct proof using cyclic subrepresentations, which avoids the classification of finite groups of Clifford
translations of the sphere.
\begin{proposition}\label{prop:roundgroup}
If $\Gamma\subset \OO(n+1)$ is a finite CW subgroup of the round sphere, then
$C_{\OO(n+1)}(\Gamma)$ is transitive on the sphere.
\end{proposition}
\begin{proof}
Put $V=\R^{n+1}$. For a unit vector $x$, define the cyclic real
$\Gamma$-submodule $V_x=\operatorname{span}\{\gamma x:\gamma\in\Gamma\}$.
For any unit vectors $x,y$ and any $\gamma,\eta\in\Gamma$, the CW property
of $\gamma^{-1}\eta$ gives
\begin{equation}\label{eq:gram}
 \inn{\gamma x}{\eta x}
 =\inn{x}{\gamma^{-1}\eta x}
 =\inn{y}{\gamma^{-1}\eta y}
 =\inn{\gamma y}{\eta y}.
\end{equation}
Hence the rule
\[
 T_0\left(\sum_{\gamma}a_\gamma\gamma x\right)
 =\sum_{\gamma}a_\gamma\gamma y
\]
is a well-defined orthogonal isomorphism $V_x\to V_y$: equality of
Gram matrices shows that a zero linear combination on one side is zero
on the other and that norms are preserved. The map intertwines the
$\Gamma$-actions and sends $x$ to $y$.

The orthogonal complements $V_x^\perp$ and $V_y^\perp$ are
$\Gamma$-submodules. Complete reducibility of real representations of
finite groups, and cancellation of equal irreducible multiplicities,
show that these complements are isomorphic as $\Gamma$-modules. Choose
an intertwining isomorphism $S:V_x^\perp\to V_y^\perp$. Its polar factor
$T_1=S(S^*S)^{-1/2}$ is orthogonal and still intertwines the actions,
since $S^*S$ commutes with $\Gamma$. The map $T=T_0\oplus T_1$ therefore
belongs to $C_{\OO(n+1)}(\Gamma)$ and satisfies $Tx=y$. As $x,y$ are
arbitrary, the centralizer is transitive.
\end{proof}

A properly discontinuous action on a compact sphere has finite deck
group. Proposition~\ref{prop:roundgroup} supplies a transitive group
commuting with $\Gamma$, whose action descends to the quotient. Hence
Theorem~A holds for round Riemannian spheres.

In the non-Riemannian case of positive curvature,
Proposition~\ref{prop:models} identifies the covering manifold after scaling
with $(S^{2m-1},F_s)$ for $0<s<1$. Corollary~\ref{cor:subgroups} gives
\[
 \Gamma\subseteq Z(\UU(m)),\qquad C_{\UU(m)}(\Gamma)=\UU(m).
\]
The latter group acts transitively on the sphere. Its action descends
to the quotient, proving homogeneity. This completes the proof of
Theorem~A in all curvature cases. The first three parts of Theorem~B
have also been proved.

Before completing the proof of Theorem~B, we apply Theorem~A to geodesic orbit Finsler spheres of positive constant flag curvature.

\begin{corollary}\label{cor:go}
Let $(S^n,F)$, $n\geq2$, be a geodesic orbit Finsler sphere of positive
constant flag curvature. If $\Gamma\leq\Isom(S^n,F)$ acts freely and
properly discontinuously, then the quotient is homogeneous if and
only if $\Gamma$ is a CW subgroup.
\end{corollary}
\begin{proof}
The geodesic orbit property implies homogeneity. By the classification
of Xu \cite{XuGO}, a geodesic orbit Finsler sphere of
constant positive flag curvature is Randers (after rescaling to
curvature one). The assertion is now Theorem~A.
\end{proof}

To complete Theorem~B, we describe the quotients by the scalar deck groups
classified in Corollary~\ref{cor:subgroups}.
For $k\geq1$, let $\Gamma_k=\{e^{2\pi\ii j/k}I_m:0\leq j<k\}$.
Every nonidentity scalar rotation has no fixed point on the unit sphere.
Thus $\Gamma_k$ acts freely, and the induced quotient is the standard
lens space $L^{2m-1}(k;1,\ldots,1)=\Gamma_k\backslash S^{2m-1}$.

The navigation data descend to the quotient and yield a non-Riemannian
Randers metric $\bar F_s$. It has constant flag curvature one, by local
isometry, and it is homogeneous under $\UU(m)/\Gamma_k$.
Since $\Gamma_k$ is central, its normalizer in the full isometry group
is all of $\UU(m)$. Consequently, by \eqref{eq:normalizer},
\begin{equation}\label{eq:lensisom}
 \Isom(L^{2m-1}(k;1,\ldots,1),\bar F_s)=\UU(m)/\Gamma_k.
\end{equation}
The universal cover is simply connected ($m\geq2$), so the fundamental
group is $\Z/k\Z$. This proves the remaining part of Theorem~B.

\begin{corollary}\label{cor:classification}
Every connected homogeneous Randers manifold with a non-Riemannian
metric of positive constant flag curvature is, up to scaling and isometry, one of the
spaces $(L^{2m-1}(k;1,\ldots,1),\bar F_s)$, where $m\geq2$, $k\geq1$ and
$0<s<1$. Conversely, each of these spaces is homogeneous with positive
constant flag curvature. Its full isometry group is given by
\eqref{eq:lensisom}.
\end{corollary}
\begin{proof}
Lift the Randers metric to the universal cover. By
Corollary~\ref{cor:necessary}, the cover is homogeneous and the deck group
is a CW subgroup. Apply Theorem~B. The converse and the isometry group
formula were proved above.
\end{proof}

In this classification the parameters are also intrinsic once the
curvature is normalized: $m$ is determined by the dimension, $k$ by the
order of the fundamental group, and $s$ by the constant length of the
navigation vector field, which is preserved by isometries. Thus distinct
triples $(m,k,s)$ yield nonisometric normalized models.

\subsection{Explicit forward displacement}

\begin{proposition}\label{prop:angle}
For $A_\theta=e^{\ii\theta}I_m$ with $0\leq\theta<2\pi$, the forward
CW displacement on $(S^{2m-1},F_s)$ is
\begin{equation}\label{eq:delta}
 \delta_{F_s}(A_\theta)
 =D_s(\theta):=\min\left\{\frac{\theta}{1+s},
             \frac{2\pi-\theta}{1-s}\right\}.
\end{equation}
For a metric of flag curvature $K>0$, the right-hand side is divided
by $\sqrt K$.
\end{proposition}
\begin{proof}
Proposition~\ref{thm:distance} gives the unique solution of
$\arccos\cos(\theta-sc)=c$. If $\theta\leq(1+s)\pi$, then
$c=\theta/(1+s)\in[0,\pi]$ satisfies the equation because
$\theta-sc=c$. If $\theta\geq(1+s)\pi$, then
$c=(2\pi-\theta)/(1-s)\in[0,\pi]$ satisfies it because
$\theta-sc=2\pi-c$. The stated minimum combines these two cases.
Scaling the metric proves the last assertion.
\end{proof}

The formula also holds for $s=0$ in the round case. In particular, for
$0\leq j<k$ the displacement of the $j$th scalar deck transformation is
\begin{equation}\label{eq:deckdelta}
 \frac{2\pi}{k\sqrt K}\min\left\{\frac{j}{1+s},\frac{k-j}{1-s}\right\}.
\end{equation}

\begin{corollary}\label{cor:involution}
On a homogeneous non-Riemannian Randers sphere of constant flag
curvature $K>0$, the round antipodal map $x\mapsto -x$ is the unique
nonidentity CW involution. Its displacement equals $\pi/((1+s)\sqrt K)$.
\end{corollary}
\begin{proof}
A CW involution equals its own inverse, and therefore is scalar by
Theorem~\ref{thm:inverse}. The only nonidentity scalar involution is
$-I_m$. Apply Proposition~\ref{prop:angle} with $\theta=\pi$.
\end{proof}

\section{Positive-curvature rigidity}\label{sec:rigidity}

We now remove the homogeneity hypothesis in positive curvature. Let
$(M,F)$ be connected, simply connected and forward complete Randers manifold, with
constant flag curvature $K>0$. The Finsler Bonnet--Myers theorem
\cite[Theorem~7.7.1]{BCS} implies compactness, since the Ricci curvature in a unit
direction equals $(n-1)K$. The navigation metric $h$ is consequently
complete. By \eqref{eq:BRS}, $h$ has positive constant sectional
curvature, and thus $\sigma=0$ and $W$ is Killing. Scaling to $K=1$,
we obtain the unit round sphere with wind
\begin{equation}\label{eq:generalwind}
 W(x)=Bx,\qquad B\in\mathfrak{so}(n+1),\qquad \norm{B}_{\mathrm{op}}<1.
\end{equation}
The operator norm bound is equivalent to the pointwise strong
convexity condition on the compact sphere.

To determine the full isometry group, we use the orthogonal
eigenspace decomposition of $-B^2$,
\begin{equation}\label{eq:winddecomp}
 \R^{n+1}=V_0\oplus V_1\oplus\cdots\oplus V_r,
 \quad B|_{V_0}=0,\quad B|_{V_j}=s_jJ_j\quad(j\geq1),
\end{equation}
where $V_0=\ker B$ and $0<s_1<\cdots<s_r<1$. Each $J_j$ is an
orthogonal complex structure on $V_j$, whose real dimension is $2m_j$.
Write $m_0=\dim V_0$. Lemma~\ref{lem:isom} implies
\begin{equation}\label{eq:generalI}
 \Isom(S^n,F)=C_{\OO(n+1)}(B)
 \cong\OO(m_0)\times\prod_{j=1}^r\UU(m_j).
\end{equation}
A zero-dimensional factor is omitted. This is the product of
orthogonal and unitary groups appearing in \cite[Section~6]{XuAntipodal}.
A matrix commuting
with $B$ must preserve the eigenspaces of $-B^2$, and within each
nonzero eigenspace it must commute with the complex structure $J_j$.
Conversely these conditions suffice.

For later use, we record the following criterion for homogeneity, which follows immediately from the proof
of Proposition~\ref{prop:models}(3).

\begin{lemma}\label{lem:homcriterion}
The Randers metric determined by \eqref{eq:generalwind}
is homogeneous if and only if $B^2=-s^2I$,  for some $s\in[0,1)$.
\end{lemma}

To study inverse pairs of CW translations and their squares, we
express the navigation criterion in spectral form. With $K=1$,
for $A\in C_{\OO(n+1)}(B)$ and $c\in[0,\pi]$ we have
\begin{equation}\label{eq:general-spectral}
 A\in\mathcal C_F(c)\quad\Longleftrightarrow\quad
 e^{-cB}A+(e^{-cB}A)^T=2\cos c\,I,
\end{equation}
where $\mathcal C_F(c)$ denotes the set of $F$-isometries of constant
forward displacement $c$. Indeed, the round distance is the arccosine
of the ambient real inner product, and Corollary~\ref{cor:navCW}
together with real polarization gives the equivalence.

On each positive-speed space \(V_j\), the unitary operator \(A|_{V_j}\)
has an orthonormal complex eigenbasis. The associated real planes have
\(B=s_jJ_j\) and \(A\) a rotation of angle \(\theta\) in the
\(J_j\)-orientation. On \(\ker B\) the real orthogonal normal form
gives rotation planes and real eigenlines. We may orient the zero-speed
planes arbitrarily. On any plane the forward displacement at every
unit vector is \(D_s(\theta)\), with angles reduced modulo \(2\pi\):
the round distance in \eqref{eq:distance} is
\(\arccos(\cos(\theta-st))\), so the proof of
Proposition~\ref{prop:angle} applies in the ambient sphere.
A real eigenline has \(s=0\) and angle \(0\) or \(\pi\).

For later use, the smallest and largest of these summand displacements
are the minimum and maximum of \(x\mapsto d_F(x,Ax)\) on the sphere.
Indeed, decompose a unit vector \(x=\sum_j x_j\) according to the
planes and lines above. If the angle and speed on summand \(j\) are
\(\theta_j,s_j\), then
\[
 \langle x,e^{-tB}Ax\rangle
   =\sum_j \|x_j\|^2\cos(\theta_j-s_jt).
\]
At the smallest summand displacement, each summand's round distance
is at least \(t\), by the strict decrease in \eqref{eq:decreasing}.
The weighted cosine identity then gives \(d_h(x,e^{-tB}Ax)\geq t\).
At the largest summand displacement the reverse inequality holds.
The unique root in \eqref{eq:distance} lies between these two values,
and vectors in the corresponding summands attain them. In particular,
\(A\) and \(A^{-1}\) have constant forward displacements \(c,d\) precisely when
each summand satisfies
\begin{equation}\label{eq:twoeq}
 D_s(\theta)=c,\qquad D_s(-\theta\bmod 2\pi)=d.
\end{equation}
An isometry of constant displacement zero is the identity.

For \(c,d>0\), solving \eqref{eq:twoeq} for the navigation speed \(s\)
and the rotation angle \(\theta\) yields the following normal form.

\begin{theorem}\label{lem:twospeeds}
Let \(A\in C_{\OO(n+1)}(B)\) and \(0<d\leq c\leq\pi\).
Set \(T=c+d\) and
\begin{equation}\label{eq:twospeeds}
 s_L=\frac{c-d}{T},\qquad s_H=\frac{2\pi}{T}-1.
\end{equation}
Then \(A\) and \(A^{-1}\) have constant forward displacements \(c,d\),
respectively, if and only if each joint invariant rotation plane or
real eigenline satisfies one of the following conditions:
\begin{enumerate}
\item \(s=s_L\) and \(\theta\equiv-2cd/T\pmod{2\pi}\).
When \(c=d\), the sign of the angle may be chosen either way.
\item \(s=s_H<1\) and \(\theta\equiv 2\pi c/T\pmod{2\pi}\).
\end{enumerate}
A real eigenline can occur only at \(c=d=\pi\).
The high-speed prescription is admissible exactly when \(T>\pi\),
and then it gives a speed distinct from \(s_L\) precisely when
\(c<\pi\). At \(c=\pi\) the two prescriptions coincide.
\end{theorem}
\begin{proof}
By \eqref{eq:twoeq}, it suffices to solve the two scalar equations
on each summand. Since \(c>0\), the angle is in \((0,2\pi)\).
The branch cutoffs for \(D_s(\theta)\) and \(D_s(2\pi-\theta)\)
are \((1+s)\pi\) and \((1-s)\pi\) in the \(\theta\)-coordinate.
The resulting values are
\begin{equation}\label{eq:branches}
(c,d)=
\begin{cases}
 \bigl(\theta/(1+s),\,\theta/(1-s)\bigr),
       &0<\theta\leq (1-s)\pi,\\
 \bigl(\theta/(1+s),\,(2\pi-\theta)/(1+s)\bigr),
       &(1-s)\pi\leq\theta\leq(1+s)\pi,\\
 \bigl((2\pi-\theta)/(1-s),\,(2\pi-\theta)/(1+s)\bigr),
       &(1+s)\pi\leq\theta<2\pi.
\end{cases}
\end{equation}
The adjacent formulas agree at their common endpoints.
The first branch requires \(s=0\) because \(c\geq d\), and then
\(c=d=\theta\). The middle branch gives \(s=s_H\) and
\(\theta=(1+s_H)c\). The last branch gives \(s=s_L\) and
\(2\pi-\theta=(1-s_L)c=(1+s_L)d=2cd/T\).

For the converse, the angle in the last branch is at least
\((1+s_L)\pi\) because \(c\leq\pi\). If \(s_L=0\), the alternative
sign gives \(\theta=c\leq\pi\) in the first branch. For the middle
branch, \((1+s_H)c\leq (1+s_H)\pi\) and
\(2\pi-(1+s_H)c=(1+s_H)d\leq (1+s_H)\pi\), which gives the lower
cutoff as well. Thus the listed angles give exactly \(c,d\) by
\eqref{eq:branches}. Equation~\eqref{eq:general-spectral}
gives constant displacement globally from the conditions on the
orthogonal summands.

A real eigenline lies in \(\ker B\) and can only carry the eigenvalue
\(-1\), which gives \(c=d=\pi\).
Finally \(0\leq s_L<1\), \(s_H\geq0\), and
\(s_H-s_L=2(\pi-c)/T\). These identities give the admissibility and
coincidence assertions.
\end{proof}

\begin{corollary}\label{cor:twoexist}
Suppose the Randers metric in \eqref{eq:generalwind} is nonhomogeneous.
A nonidentity \(A\) with both \(A\) and \(A^{-1}\) CW exists if and only
if \(-B^2\) has exactly two distinct eigenvalues \(s_L^2<s_H^2\) and
\(\dim\ker B\) is even. After interchanging \(A\) and \(A^{-1}\) if
necessary, its displacements are
\begin{equation}\label{eq:speeds-to-times}
 c=\frac{\pi(1+s_L)}{1+s_H},\qquad
 d=\frac{\pi(1-s_L)}{1+s_H}.
\end{equation}
For this ordering the admissible isometries form one conjugacy class
in \(C_{\OO(n+1)}(B)\). In particular, a non-Riemannian Randers sphere
of even dimension admits no nonidentity inverse pair.
\end{corollary}
\begin{proof}
By Lemma~\ref{lem:homcriterion} at least two speeds occur.
Theorem~\ref{lem:twospeeds} allows exactly two, forces \(c<\pi\),
and therefore excludes real eigenlines. This implies that the kernel
has even dimension. Solving \eqref{eq:twospeeds} for \(c,d\) gives
\eqref{eq:speeds-to-times}.

Conversely, given such \(B\), the values in \eqref{eq:speeds-to-times}
satisfy \(0<d\leq c<\pi\) and \(T>\pi\).
On the positive-speed spaces take the scalar rotations specified in
Theorem~\ref{lem:twospeeds}. If \(s_L=0\), take on \(\ker B\) the
rotation \(\cos c\,I+\sin c\,J_0\), with \(J_0\) any orthogonal
complex structure. This has the prescribed angles. Conversely every
allowable zero-speed restriction has this form, since
\((A-\cos c\,I)/\sin c\) on that space is an orthogonal complex
structure. All such structures are conjugate by \(\OO(\ker B)\),
which proves uniqueness up to conjugacy.
If the sphere dimension is even, the ambient dimension and the
kernel dimension are odd. A nonzero \(B\) in that case has at least
two distinct speeds, so the preceding criterion excludes an
inverse pair.
\end{proof}

For an isometry \(Q\) of the sphere, write
\[
 \operatorname{osc}_F(Q)=\max_x d_F(x,Qx)-\min_x d_F(x,Qx).
\]

We now use the normal form in Theorem~\ref{lem:twospeeds}
to determine when squaring preserves the CW property.

\begin{theorem}\label{prop:smaller}
Assume that both speeds in Theorem~\ref{lem:twospeeds} occur and are
distinct. In curvature-one units,
\begin{align}
 \operatorname{osc}_F(A^2)&=\frac{T(\pi-c)}{c}>0,\label{eq:osc-large}\\
 \operatorname{osc}_F(A^{-2})&=
 \begin{cases}
 0,&d\leq\pi/2,\\[2pt]
 \dfrac{T(2d-\pi)(\pi-c)}{d(T-\pi)},&d>\pi/2.
 \end{cases}\label{eq:osc-small}
\end{align}
In the first case of \eqref{eq:osc-small}, \(A^{-2}\) has displacement
\(2d\). The threshold in curvature \(K>0\) is \(\pi/(2\sqrt K)\).
\end{theorem}
\begin{proof}
Here \(T>\pi\) and \(\pi/2<c<\pi\). Set \(p=c/T\) and \(q=d/T\).
Use representatives \(-2cd/T\) and \(-2\pi q\) for the low- and
high-speed angles of \(A\). The sign of the low-speed angle at
\(s_L=0\) is immaterial for displacement. Both absolute angles
are in \((0,\pi]\), and the low-speed angle has absolute value
strictly less than \(\pi\).

On the low-speed space, \(1+s_L=2p\) and \(1-s_L=2q\).
Doubling the angle in \eqref{eq:delta} gives
\begin{align*}
 L_+ &= \min\{\pi/p-2d,\,2c\}=\pi/p-2d,\\
 L_- &= \min\{2d,\,2d+T(\pi-2d)/d\},
\end{align*}
for \(A^2\) and \(A^{-2}\), respectively. The indicated branch for
\(L_+\) follows from \(c>\pi/2\).
On the high-speed space,
\(1+s_H=2\pi/T\) and \(1-s_H=2(T-\pi)/T\), so the corresponding
displacements are
\begin{align*}
 H_+ &= \min\{c-d,\,2\pi d/(T-\pi)\}=c-d,\\
 H_- &= \min\{2d,\,2d+T(\pi-2d)/(T-\pi)\}.
\end{align*}
At \(c=d\) the high-speed square has angle zero modulo \(2\pi\),
and both displayed minima give zero there. The branch for \(H_+\)
follows from \(d>T-\pi\).

The global extrema occur on these summands as shown above
\eqref{eq:twoeq}. We have \(L_+-H_+=\pi/p-T=T(\pi-c)/c\).
For \(d\leq\pi/2\) both \(L_-\) and \(H_-\) equal \(2d\).
For \(d>\pi/2\) the second terms are selected, and subtraction gives
\[
 L_- - H_-
  = T(2d-\pi)\left(\frac{1}{T-\pi}-\frac{1}{d}\right)
  = \frac{T(2d-\pi)(\pi-c)}{d(T-\pi)}>0.
\]
Finally, multiplying the metric by \(\sqrt K\) multiplies all
displacements by \(\sqrt K\).
\end{proof}

\begin{proof}[Proof of Theorem~\ref{thm:threeintro}]
Use the normalized spherical model \eqref{eq:generalwind}, and exchange
\(A\) with \(A^{-1}\) if needed so that \(c\geq d\).
If two speeds occurred, \eqref{eq:osc-large} would contradict the CW
property of \(A^2\). Thus the wind has one speed, and
Lemma~\ref{lem:homcriterion} gives homogeneity. If the wind is nonzero,
Theorem~\ref{thm:inverse} makes \(A\) scalar unitary.
Example~\ref{ex:twoinverse} shows that the inverse pair alone can occur
on a nonhomogeneous sphere.
\end{proof}

\begin{example}\label{ex:twoinverse}
On $S^3\subset\C^2$, take the round navigation data
\[
 B=\diag(\tfrac17\ii,\tfrac57\ii),\qquad
 A=\diag(e^{-4\pi\ii/7},e^{8\pi\ii/7}).
\]
The two wind speeds are unequal, so the metric $F$ is nonhomogeneous
by Lemma~\ref{lem:homcriterion}. It has flag curvature one by
\eqref{eq:BRS}. The matrix $A$ commutes with $B$. With $c=2\pi/3$ and
$d=\pi/2$, direct multiplication gives
\[
 e^{-cB}A=\diag(e^{-2\pi\ii/3},e^{2\pi\ii/3}),\qquad
 e^{-dB}A^{-1}=\diag(\ii,\ii).
\]
Thus \eqref{eq:general-spectral} yields
$\delta_F(A)=2\pi/3$ and $\delta_F(A^{-1})=\pi/2$ globally.
However, for the standard unit coordinate vectors $e_1,e_2$,
\[
 d_F(e_1,A^2e_1)=3\pi/4,\qquad d_F(e_2,A^2e_2)=\pi/6.
\]
Thus \(A^2\) fails the CW condition, while \(A^{-2}\) has
constant displacement \(\pi\) by Theorem~\ref{prop:smaller}.
The element \(A\) has order seven and both eigenvalues are
primitive seventh roots, so all its nonidentity powers act freely.
This example attains the threshold in Theorem~\ref{prop:smaller}.

For an example with equal displacements and a zero speed, take
\(B=\diag(0,\ii/3)\) and \(A=\diag(e^{3\pi\ii/4},-1)\) on \(S^3\).
Theorem~\ref{lem:twospeeds} gives \(c=d=3\pi/4\). Each square moves
the first coordinate vector a distance \(\pi/2\) and fixes the second.
\end{example}

\begin{proof}[Proof of Theorem~C]
Take any nonidentity $A$ in the CW subgroup. Its inverse and both
squares $A^2,A^{-2}$ belong to the subgroup, so
Theorem~\ref{thm:threeintro} applies. Homogeneity follows for the given subgroup. If the subgroup acts properly
discontinuously, it acts freely because every nonidentity CW
translation has positive displacement. Theorem~A now proves homogeneity
of the quotient.
\end{proof}




\begin{corollary}\label{cor:strong}
Let $(M,F)$ be connected, simply connected, forward complete,
non-Riemannian Randers manifold, and of positive constant flag curvature. Let $\Gamma$
be a nontrivial subgroup of $\Isom(M,F)$ acting freely and properly
discontinuously. Then the following are equivalent:
\begin{enumerate}
\item $\Gamma$ is a CW subgroup;
\item $\Gamma\backslash(M,F)$ is homogeneous;
\item after rescaling to curvature one and choosing an isometry of the
cover, $M=S^{2m-1}$, $W(x)=s\ii x$ with $0<s<1$, and $\Gamma=\Gamma_k$
for $m\geq2$, $k\geq2$.
\end{enumerate}
\end{corollary}
\begin{proof}
Theorem~C followed by Theorem~B proves that (1) implies (3). The
standard scalar quotient is homogeneous, so (3) implies (2).
Corollary~\ref{cor:necessary} shows that (2) implies (1).
\end{proof}

\begin{remark}
Every Randers sphere has the trivial CW subgroup. For instance,
Example~\ref{ex:twoinverse} shows why Theorem~C requires a
nontrivial subgroup.
\end{remark}

The following examples on $S^3$ illustrate the distinction between
individual CW translations and CW subgroups.

\begin{example}
Let $S^3\subset\C^2$ carry $F_{1/2}$ and put
$A=e^{2\pi\ii/3}I_2$. The cyclic group $\langle A\rangle$ acts freely
and is a CW subgroup. Equation~\eqref{eq:delta} yields
\[
 \delta_F(A)=\frac{4\pi}{9},\qquad
 \delta_F(A^{-1})=\frac{8\pi}{9}.
\]
The two constant displacements are unequal, illustrating that inverse
rigidity does not require equality of forward and reverse displacement.
The quotient is $L^3(3;1,1)$ with its homogeneous Randers metric.
\end{example}

\begin{example}
On $S^3\subset\C^2$ take the wind $W(x)=\frac13\ii x$ and the matrix
\[
 A=\diag(e^{4\pi\ii/5},e^{-2\pi\ii/5}).
\]
The spectral criterion \eqref{eq:spec}, with $s=1/3$ and $c=3\pi/5$,
shows that $A$ is a CW translation of displacement $3\pi/5$. The matrix
has order five and both its eigenvalues are primitive fifth roots of
unity, so every nonidentity power acts without fixed points.
Nevertheless $A^{-1}$ is not a CW translation. In fact, for the standard
unit coordinate vectors $e_1,e_2\in\C^2$, the navigation distance
calculation on their eigenlines gives
\[
 d_F(e_1,A^{-1}e_1)=\frac{9\pi}{10},\qquad
 d_F(e_2,A^{-1}e_2)=\frac{3\pi}{10}.
\]
Thus $\langle A\rangle$ is not a CW subgroup and the quotient is not
homogeneous, by Theorem~A. More explicitly, its connected isometry
group is induced by the diagonal torus $\UU(1)\times\UU(1)$, the
centralizer of $A$ in $\UU(2)$; its orbits preserve $|z_1|^2$.
The underlying lens space can be presented as $L^3(5;2,-1)$.
The CW condition on this generating set therefore fails to imply
homogeneity of the quotient.
\end{example}

\begin{example}
Let $S^3\subset\C^2$ carry the navigation wind
\[
 W(z_1,z_2)=(\tfrac13\ii z_1,\tfrac12\ii z_2).
\]
Its length is nonconstant, so Lemma~\ref{lem:homcriterion} shows that
this Randers metric is not homogeneous, although its flag curvature
is one. By Theorem~C it has no nontrivial CW subgroup.
It does, however, admit nonidentity individual CW translations.
In fact, the forward antipodal map (cf.~\cite{XuAntipodal}) for every
wind of the form \eqref{eq:generalwind} on a unit sphere is given by
\begin{equation}\label{eq:antipodalnav}
 a(x)=-e^{\pi B}x.
\end{equation}
The matrix $-e^{\pi B}$ commutes with $B$ and is orthogonal, so it is
an $F$-isometry. Moreover, $\varphi_{-\pi}a(x)=-x$. Since the round
antipodal map has displacement $\pi$, Corollary~\ref{cor:navCW} gives
$d_F(x,a(x))=\pi$ for every $x$. In particular, the global forward
diameter of such a Randers sphere equals $\pi$: every distance is at
most $\pi$ by \eqref{eq:distance}, and \eqref{eq:antipodalnav} attains
this bound from every point. The map composes the round antipodal
involution with the time-\(\pi\) navigation flow.
\end{example}

\section{Forward-complete covers and counterexamples}\label{sec:extensions}

Having treated positive curvature in Theorem~C, we now turn to
forward-complete Randers covers of nonpositive constant flag curvature.

For forward-complete Randers metrics of zero flag curvature and
vanishing \(S\)-curvature, local Minkowskianity also follows from
Shen \cite[Theorem~1.2]{ShenFlat}.
Javaloyes and S\'anchez obtain related completeness results and a fixed
point of a proper homothety in their global classification of wind
Riemannian structures \cite{JS}. The argument below uses one-sided
completeness of the ordinary Randers metric. The Funk example
in \cite[Section~7]{BryantHuangMo} illustrates how proper
homotheties can arise in negative curvature. We use
forward completeness in the form that a curve of finite forward
length has a limit at its terminal time. Indeed it lies in a compact
forward ball by Hopf--Rinow, and the length of its terminal pieces
tends to zero.

\begin{lemma}\label{lem:killingcomplete}
If a forward-complete Randers metric has Killing navigation wind,
its Riemannian background is complete.
\end{lemma}
\begin{proof}
Write \(s=\|W\|_h\) along an integral curve of \(W\). Since \(W\)
is Killing, \(s\) is constant along that curve, and the navigation
formula gives \(F(W)=s/(1+s)\) and \(F(-W)=s/(1-s)\).
A finite terminal time in either direction would therefore give a
limit in \(M\), allowing the integral curve to extend by the
ordinary differential equation for the wind. Thus the flow
\(\varphi_t\) exists for all \(t\).

Fix \(x\in M\) and \(r>0\). For \(d_h(x,y)<r\), choose a path
\(\eta:[0,r]\to M\) of \(h\)-speed at most one from \(x\) to \(y\).
Then \(t\mapsto\varphi_t(\eta(t))\) has \(F\)-speed at most one by
\eqref{eq:balls}. It follows that the open \(h\)-ball of radius
\(r\) about \(x\) lies in
\(\varphi_{-r}(\overline B_F^+(x,r))\), a compact set. An \(h\)-Cauchy
sequence lies in one such compact set and converges.
\end{proof}

\begin{proposition}\label{prop:nonpositive}
Let \((M,F)\) be connected, simply connected and forward complete
with constant flag curvature \(K\leq0\).
If \(K=0\), it is a Randers--Minkowski space and its CW translations
are ordinary translations. If \(K<0\), the identity is its only
CW translation. In the latter case, if the wind is non-Killing,
all \(F\)-isometries fix a common point.
\end{proposition}
\begin{proof}
Let \(\sigma\) be as in \eqref{eq:BRS}. If \(\sigma=0\),
Lemma~\ref{lem:killingcomplete} identifies the navigation background
as a complete simply connected space form of curvature \(K\).
For \(K=0\), a Euclidean Killing field is affine with skew-symmetric
linear part, which vanishes by boundedness. This is the model
of Proposition~\ref{prop:flat}. For \(K<0\), the isometries
\(\varphi_t\) of \(h\) have displacement bounded by \(|t|\)
since \(\|W\|_h<1\). Lemma~\ref{lem:hyperbolic} makes each
\(\varphi_t\) the identity. Thus \(W=0\), and the same lemma
excludes nonidentity CW translations.

If \(\sigma\ne0\), then \(h\) is flat and
\(K=-\sigma^2/16<0\). Let \(X=\operatorname{sgn}(\sigma)W\);
its local positive-time flow \(\psi_t\) satisfies
\(\psi_t^* h=e^{-|\sigma|t}h\). Since \(W\) commutes with \(X\),
along an orbit from \(x\) the speed is
\(s(t)=\|W(x)\|_h e^{-|\sigma|t/2}\).
The navigation formula bounds its forward \(F\)-speed by
\(s(t)/(1-s(t))\), which is integrable on \([0,\infty)\).
A finite terminal time would therefore give a limit and an
extension. The orbit exists for all positive times and has a
limit as \(t\to\infty\), at which \(W\) is zero.
There is only one zero: for any two zeros \(x,y\), the flow
fixes both and sends any connecting path to a path of
\(h\)-length scaled by \(e^{-|\sigma|t/2}\). Hence
\(d_h(x,y)\leq e^{-|\sigma|t/2}d_h(x,y)\), which forces \(x=y\).
Every \(F\)-isometry preserves \(W\) and fixes this zero.
A CW translation with a fixed point is the identity.
\end{proof}

\begin{corollary}\label{cor:allcomplete}
Let \((M,F)\) be a forward-complete Randers manifold of constant
flag curvature. Suppose \(M\) is connected and simply connected, and
\(\Gamma\ne\{I\}\) acts freely and properly discontinuously by
isometries. Then the quotient is homogeneous if and only if
\(\Gamma\) is a CW subgroup.
\end{corollary}
\begin{proof}
Corollary~\ref{cor:necessary} gives necessity. For sufficiency,
Theorem~C treats \(K>0\), and Proposition~\ref{prop:nonpositive}
reduces \(K=0\) to a group of ordinary translations. For \(K<0\),
the same proposition rules out a nontrivial CW subgroup.
\end{proof}

The following product construction shows that the constant flag
curvature assumption in Corollary~\ref{cor:allcomplete} is essential
even for compact homogeneous covers.

\begin{proposition}\label{prop:product}
Let \((P,g)\) be a connected, simply connected homogeneous Riemannian
manifold, and let \(\Gamma\subset \Isom(P,g)\) act freely and properly
discontinuously by CW translations. If \(\Gamma\backslash P\) is
nonhomogeneous, there is a homogeneous non-Riemannian Randers metric
on \(P\times S^3\) for which \(\Gamma\) remains a CW deck group and
the quotient remains nonhomogeneous. If \(P\) is compact, both cover
and quotient are compact.
\end{proposition}
\begin{proof}
Use \(h=g\oplus h_{\mathrm{rd}}\), where \(h_{\mathrm{rd}}\) is the
unit round metric on \(S^3\subset\C^2\), and take the wind
\(W(p,z)=(0,s\ii z)\) for \(0<s<1\). This defines a strongly convex
non-Riemannian Randers metric \(F\), homogeneous under
\(\Isom(P,g)\times\UU(2)\). The wind is Killing, of constant speed \(s\).
The group \(\Gamma\) acts on the first factor, so its action on the
product is free and properly discontinuous and preserves the navigation
data.

Write \(b_\gamma=d_g(p,\gamma p)\), independent of \(p\).
With \(x=(p,z)\) and \(y=(\gamma p,z)\), the squared Riemannian
distance in \eqref{eq:distance} is
\[
 d_h(x,\varphi_{-t}y)^2
     =b_\gamma^2+\bigl(\arccos(\cos(st))\bigr)^2.
\]
The unique solution of \eqref{eq:distance} is therefore independent
of \(x\). Every \(\gamma\) is an \(F\)-CW translation.

On the quotient, put \(N=\Gamma\backslash P\) with metric \(\bar g\).
To detect the product
factors intrinsically, consider the descended data on \(N\times S^3\).
On the sphere, covariant differentiation of \(s\ii z\) is obtained by
tangential projection of \(s\ii v\) for \(v\in T_zS^3\). Its kernel is
the line spanned by \(\ii z\), since \(s\ii v\) is normal precisely
when \(v\) is a multiple of \(\ii z\). Hence, with the product connection,
\[
 TN=\ker(\nabla W)\cap W^\perp.
\]
By Lemma~\ref{lem:isom}, any isometry of the descended Randers metric
preserves this distribution and its orthogonal complement \(TS^3\).
Consequently its first component is constant on each connected
\(S^3\)-fiber and its second component is constant on each connected
\(N\)-fiber. Its inverse has the same property, and preservation of
\(h\) makes the first component an isometry of \(N\). Transitivity of
the quotient Randers isometry group would imply transitivity of
\(\Isom(N,\bar g)\), contrary to the hypothesis.
\end{proof}

Xu and Deng give a compact Riemannian example on \(\operatorname{Sp}(2)\) in
\cite[Theorem~1.2]{XuDengCounter}. The compact examples of Yan and
Zhang \cite{YanZhang} also supply inputs to
Proposition~\ref{prop:product}. The resulting Randers metrics have
nonconstant flag curvature: their Killing navigation background has
mixed planes of sectional curvature zero and sphere planes of
sectional curvature one, so \eqref{eq:BRS} precludes constant flag
curvature.



\begin{thebibliography}{99}

\bibitem{BCS}
D.~Bao, S.-S.~Chern and Z.~Shen,
\emph{An Introduction to Riemann--Finsler Geometry},
Graduate Texts in Mathematics, vol.~200, Springer, New York, 2000.

\bibitem{BRS}
D.~Bao, C.~Robles and Z.~Shen,
Zermelo navigation on Riemannian manifolds,
\emph{J. Differential Geom.} \textbf{66} (2004), 377--435.

\bibitem{BerNik}
V.~N.~Berestovskii and Yu.~G.~Nikonorov,
Clifford--Wolf homogeneous Riemannian manifolds,
\emph{J. Differential Geom.} \textbf{82} (2009), 467--500.

\bibitem{BryantEtAl}
R.~L.~Bryant, P.~Foulon, S.~Ivanov, V.~S.~Matveev and W.~Ziller,
Geodesic behavior for Finsler metrics of constant positive flag curvature
on \(S^2\), \emph{J. Differential Geom.} \textbf{117} (2021), 1--22.

\bibitem{BryantHuangMo}
R.~L.~Bryant, L.~Huang and X.~Mo,
On Finsler surfaces of constant flag curvature with a Killing field,
\emph{J. Geom. Phys.} \textbf{116} (2017), 345--357.

\bibitem{CJS}
E.~Caponio, M.~A.~Javaloyes and M.~S\'anchez,
\emph{Wind Finslerian Structures: From Zermelo's Navigation to the
Causality of Spacetimes},
Mem. Amer. Math. Soc. \textbf{300} (2024), no.~1501.

\bibitem{DengHou2009}
S. Deng and Z. Hou,
Homogeneous Einstein--Randers spaces of negative Ricci curvature,
C. R. Math. Acad. Sci. Paris
\textbf{347} (2009), 1169--1172.

\bibitem{Deng2010}
S. Deng,
Invariant Finsler metrics on polar homogeneous spaces,
Pacific J. Math.
\textbf{247} (2010), 47--74.

\bibitem{DengWolf}
S.~Deng and J.~A.~Wolf,
Locally symmetric homogeneous Finsler spaces,
\emph{Int. Math. Res. Not. IMRN} (2013), no.~18, 4223--4242.

\bibitem{DengXuGeneral}
S.~Deng and M.~Xu,
Clifford--Wolf translations of Finsler spaces,
\emph{Forum Math.} \textbf{26} (2014), 1413--1428.

\bibitem{DengXu}
S.~Deng and M.~Xu,
Clifford--Wolf translations of homogeneous Randers spheres,
\emph{Israel J. Math.} \textbf{199} (2014), 507--525.

\bibitem{JS}
M.~A.~Javaloyes and M.~S\'anchez,
Wind Riemannian spaceforms and Randers--Kropina metrics of constant flag
curvature, \emph{Eur. J. Math.} \textbf{3} (2017), 1225--1244.
\href{https://doi.org/10.1007/s40879-017-0186-9}{DOI}.

\bibitem{Robles}
C.~Robles,
Geodesics in Randers spaces of constant curvature,
\emph{Trans. Amer. Math. Soc.} \textbf{359} (2007), 1633--1651.

\bibitem{ShenFlat}
Z.~Shen,
Finsler metrics with \(K=0\) and \(S=0\),
\emph{Canad. J. Math.} \textbf{55} (2003), 112--132.

\bibitem{Wolf1960}
J.~A.~Wolf,
The manifolds covered by a Riemannian homogeneous manifold,
\emph{Amer. J. Math.} \textbf{82} (1960), 661--688.

\bibitem{Wolf1964}
J.~A.~Wolf,
Homogeneity and bounded isometries in manifolds of negative curvature,
\emph{Illinois J. Math.} \textbf{8} (1964), 14--18.

\bibitem{WolfVincent}
J.~A.~Wolf,
Vincent's conjecture on Clifford translations of the sphere,
\emph{Comment. Math. Helv.} \textbf{36} (1961), 33--41.

\bibitem{Wolf2025}
J.~A.~Wolf,
On the homogeneity conjecture, in
\emph{Symmetry in Geometry and Analysis, Volume 1},
M.~Pevzner and H.~Sekiguchi (eds.),
Progress in Mathematics, vol.~357, Birkh\"auser, Singapore, 2025,
565--606.

\bibitem{XuGO}
M.~Xu,
Geodesic orbit spheres and constant curvature in Finsler geometry,
\emph{Differential Geom. Appl.} \textbf{61} (2018), 197--206.

\bibitem{XuAntipodal}
M.~Xu,
Finsler spheres with constant flag curvature and finite orbits of prime
closed geodesics,
\emph{Pacific J. Math.} \textbf{302} (2019), 353--370.

\bibitem{XuDengCW}
M.~Xu and S.~Deng,
Clifford--Wolf homogeneous Randers spaces,
\emph{J. Lie Theory} \textbf{23} (2013), 837--845.

\bibitem{XuDengSphere}
M.~Xu and S.~Deng,
Clifford--Wolf homogeneous Finsler metrics on spheres,
\emph{Ann. Mat. Pura Appl. (4)} \textbf{194} (2015), 759--766.

\bibitem{XuDengCounter}
M.~Xu and S.~Deng,
A counter example for the Homogeneity Conjecture,
preprint, 2025. \href{https://arxiv.org/abs/2506.09471}{arXiv:2506.09471}.

\bibitem{YanZhang}
Z.~Yan and H.~Zhang,
Normal homogeneous counterexamples to Wolf's homogeneity conjecture,
preprint, 2026.
\href{https://arxiv.org/abs/2611.28771v1}{arXiv:2611.28771v1}.

\end{thebibliography}
\end{document}